\documentclass[capitalize,nameinlink,noabbrev]{siamart251216}

\usepackage{graphicx}
\usepackage[bb=boondox, bbscaled=1.06,cal=euler,scr=boondoxo,scrscaled=1.04,frak=euler,frakscaled=1.05]{mathalpha}
\usepackage{algorithm}
\usepackage{algpseudocode}
\usepackage{comment}
\usepackage{textcomp}
\usepackage{enumitem}

\newtheorem{heuristic}{Heuristic}

\usepackage{bbm,color}

\def\MaxPof{\text{{\it MaxP\kern-1pt o\kern-.25pt f}}}
\def\EatDot#1{}  

\mathcode`\@="8000
{\catcode`\@=\active \gdef@{\mkern1mu}} 

\begin{document}

\title{ The Twin Conjugate Gradient Method \\ for Multiple Right-hand Sides}

\author{ Nikki Herre\footnotemark[2] \and Ronald B. Morgan\footnotemark[2] \and Ishara  Saparamadu\footnotemark[2] \and Abby Williams\footnotemark[2] }

\maketitle

\renewcommand{\thefootnote}{\fnsymbol{footnote}}
\footnotetext[2]{Department of Mathematics, Baylor University, Waco, TX 76798-7328\\ ({\tt Nikki\_Herre1@baylor.edu}, {\tt Ronald\_Morgan@baylor.edu}, {\tt Ishara\_Saparamadu1@baylor.edu}, {\tt Abby\_Willams5@baylor.edu} ). }

\renewcommand{\thefootnote}{\arabic{footnote}}

\begin{abstract}
A simple and effective way is given for solving large symmetric systems of linear equations with multiple right-hand sides.  The same coefficients developed by the conjugate gradient method for the first right-hand side are used for the other systems.  This makes the polynomials underlying the conjugate gradient method be the same for all the right-hand sides.  Because of this shared property, this approach is called ``twin".  It gives a dramatic reduction in dot products.  
Compared to the first, the second and subsequent systems have different roundoff error properties.  They can have instability spikes in their residual norm curves, but remarkably, roundoff error corrects this.  The corresponding Lanczos iteration creates extra copies of outstanding eigenvalues that bring down the spikes.  For matrices with many outstanding eigenvalues, additional stability control may be needed and several fixes are given.  In particular, a very successful approach is to apply the Global conjugate gradient method to a few right-hand sides to generate the coefficients for the others.  Finally, seed type deflation is added in order to reduce matrix-vector products.

\end{abstract}



\pagestyle{myheadings}
\thispagestyle{plain}
\markboth{N. HERRE, R. B. MORGAN, I. SAPARAMADU, and A. WILLIAMS}{TWIN CG}

\section{Introduction}

The conjugate gradient (CG) method~\cite{HeSt,Sa03} is well-known for solving large symmetric systems of linear equations.  Here we consider systems with multiple right-hand sides.  
A new method called Twin CG is proposed.  This approach solves the first right-hand side system with regular CG, and all other systems use the same parameters (same CG coefficients) as the first.  This gives a method that is very simple to implement and has natural parallelism with blocked operations and very few dot products.  
Twin CG is effective because it applies the same residual polynomial for all right-hand sides.  Once  the first right-hand system converges, its polynomial is generally small at all the eigenvalues.  Thus it is effective for the other right-hand sides~\cite{PolyApprInv}.  A mathematically equivalent approach is in~\cite{PolyApprInv}, where polynomials are computed and used.  Here the polynomial is implemented implicitly with the reuse of first right-hand side coefficients.  An advantage of this new approach over that in~\cite{PolyApprInv} is that the residual norm accuracy can be monitored for all right-hand sides as the solution is ongoing.  Also, different accuracy solutions can be found from the same CG coefficients.

An interesting part of Twin CG is possible instability when there is an outstanding eigenvalue.  The instability is from the polynomial being ill-conditioned due to steep slope.  
However, we observe that there is natural stability control, because the Lanczos algorithm that underpins CG forms extra copies of eigenvalues.  This adds roots to the residual polynomial and makes it less steep around the outstanding eigenvalue.  This automatically handles instability in a fashion similar to what was done manually in~\cite{PPArn,PPGStable} with extra copies of roots added to stabilize a GMRES polynomial.  For extreme cases where this natural stability control is not sufficient, several possible improvements are given. These include correcting after the Twin CG phase by adding more copies of roots of the residual polynomial to deflate eigenvalue components of the residual.  Another especially effective way is to combine Twin CG with Global CG~\cite{Salk06}.

Adding seeding to Twin CG~\cite{Sm87,SmPeMi,ChWa,seed} is considered.  The subspace developed with CG applied to the first right-hand side is used for projections for the other right-hand sides.  Then Twin CG is applied to the second and other right-hand sides.  A Twin Conjugate Residual (Twin CR) method is also developed.  

Next, we mention some previous methods for the symmetric multiple right-hand side case.  This is a classical problem that has been studied extensively.  For a single symmetric positive definite system, CG is the top Krylov method.  For multiple right-hand sides, block CG methods are probably best known; see for example~\cite{OL80,OL87,NiYe,BiFr,TiMeSi}.   
Seed methods~\cite{Sm87,SmPeMi,ChWa,seed} and deflation methods~\cite{Ni,Do88,SaYeErGu,Lan-DR,KaRi} have also been developed.

Block CG is sometimes able to significantly reduce the number of matrix-vector products, because it builds a very large subspace that deflates small eigenvalues~\cite{bgdr}.  However, the number of dot products grows quadratically as the number of right-hand sides increases.  
There is a possibility of degeneracy developing in the right-hand sides as the method runs, but more reliable versions are now available~\cite{NiYe,Du01,BiFr,JiLi,TiMeSi}.  
We compare Twin CG with a version of Block CG from~\cite{Du01} (see also~\cite{TiMeSi}) in Section 8.  Here we give reasons for considering Twin CG, in spite of the effectiveness of Block CG: 1) For many matrices, the reduction in matrix-vector products by Block CG makes it a very good approach.  However, in some computing situations, the reduction of dot products by Twin CG may be more important, 2) Seed methods can make Twin CG more competitive with Block CG in terms of matrix-vector products, especially if less accurate solutions are required.  We plan to work on improving seed methods in the future, 3) Twin CG leads to other twin methods such as Twin BiCG that have a greater advantage in reducing matrix-vector products, 4) For very large problems or when there is limited storage (such as running on one GPU), Twin CG can be applied separately to groups of right-hand sides.  Block CG can also be applied to separate groups, but with an impact on its convergence, and 5) Twin CG can be applied when the right-hand sides appear one at a time, while Block CG needs all right-hand sides to be available simultaneously.


Section 2 has Twin CG with examples.  A combination of Twin CG and Global CG is given for the possibility of right-hand sides skewed with respect to eigenvector components.  Automatic stability control is discussed in Section 3.  Then there are three added corrections for stability in Section 4.  Section 5 also addresses stability, now with the help of Global CG.  The next section gives the Twin CR method for indefinite problems.  Then seeded Twin CG is in Section 7, and comparison to Block CG is in Section 8.


\section{Twin Conjugate Gradient Method for Multiple Right-hand Sides}

Before defining the new Twin CG method, the idea of using the same polynomial for solving several right-hand is motivated by looking at CG residual polynomials.
 
\subsection{CG Polynomials}
 
The conjugate gradient iteration (CG)~\cite{HeSt} solves a system of symmetric or Hermitian linear equations.  It is a Krylov subspace method, so it also is a polynomial method.  We assume there are $nev$ systems with different right-hand sides, so $Ax^{(i)} = b^{(i)}$ for $i=1, \ldots,nev$.  Let the CG solutions for these systems be 
\begin{equation} \label{Eq:CGpoly}
    \hat x^{(i)} = p_i(A)b^{(i)},
\end{equation}
for polynomials $p_i$.
The CG residuals are \[r^{(i)} = b^{(i)} - A \hat x^{(i)} = \pi_i(A)b^{(i)},\] for residual polynomials $\pi_i$.  So $\pi_i(A) = I - A p_i(A)$.
The following example shows how the CG residual polynomials for several right-hand sides can be related to each other.

\begin{figure}[t!]
\begin{center}
\includegraphics[width=4.25in]{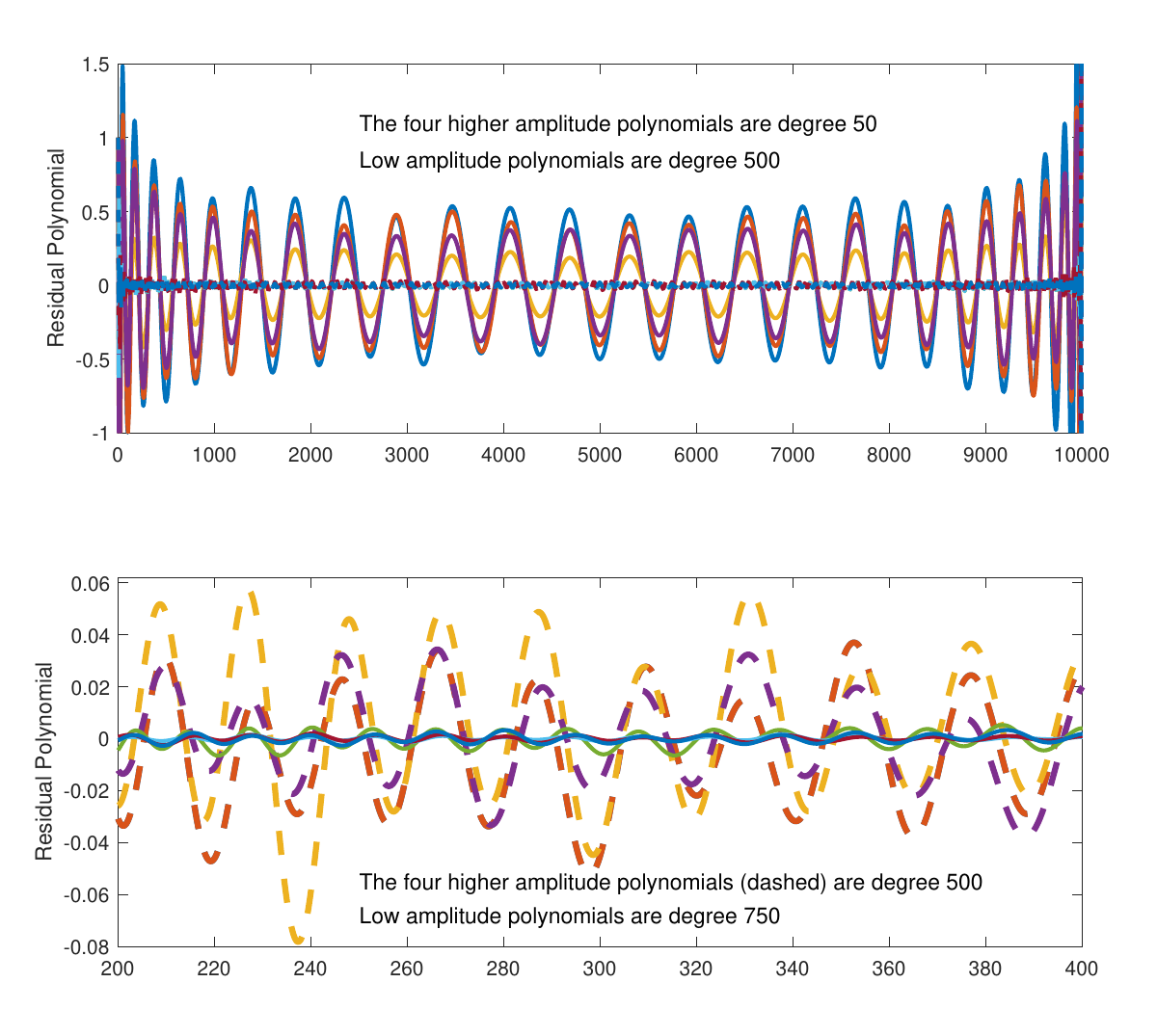}
\end{center}

\vspace*{-20pt}
\caption{\label{fig:firstexpolys} Diagonal matrix from Example 1.  Top has CG residual polynomials of degree 50 and 500, for four right-hand sides.  The bottom of the figure has degree 500 and 750 polynomials over a portion of the spectrum. }
\end{figure}

\begin{figure}[t!]
\begin{center}
\includegraphics[width=5.in]{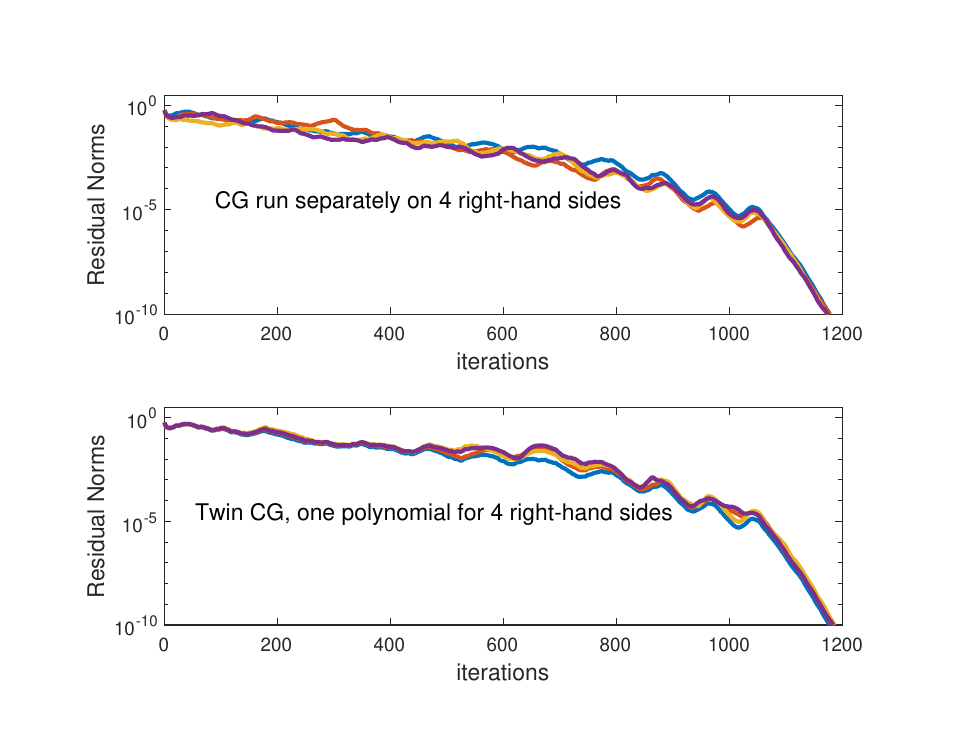}
\end{center}

\vspace*{-30pt}
\caption{\label{fig:firstex} Diagonal matrix for Examples 1 and 2.  Top of the figure has residual norm convergence for four random right-hand sides.  The bottom has the systems solved with Twin CG. }
\end{figure}

{\it Example 1.} 
The matrix is diagonal of size $n=10{,}000$ with diagonal entries $0.1, 0.2, 0.3, \ldots 0.9, 1, 2, 3, \ldots 9990, 9991$.  We use four right-hand sides that are generated with random normal entries, then normed to one.  The top of Figure~\ref{fig:firstex} has the residual norm convergence for applying CG to solve each of these systems.  Figure~\ref{fig:firstexpolys} has $\pi_i$ polynomials of different degrees corresponding to these solutions.  The top part has them at degree 50, and they vary significantly in amplitude.  The degree 500 $\pi_i$ polynomials are also given, and one cannot tell them apart from each other.  But in the bottom of the figure, there is a closeup of these polynomials between 200 and 400, and now we see there again are differences.  Also given are the degree 750 polynomials.  While they still have some variation, they are closer together along with moving toward value zero.  This shows why using the polynomial for one right-hand side can be effective on the others.  As their degrees increase, the polynomials all become small over the spectrum.  This makes them fairly interchangeable.  

\subsection{Twin CG}

We wish to use the CG polynomial developed in solving one right-hand side system for the other right-hand sides.  This idea is mentioned in~\cite{PolyApprInv} for nonsymmetric matrices, where a polynomial that approximates $A^{-1}$ is found explicitly.  Then this polynomial is applied to solve multiple right-hand sides.  Here we again apply the polynomial, but without determining it.  Instead, we simply use the same iteration coefficients for all right-hand sides.  
As mentioned in the Introduction, this approach is called Twin CG.
As an example, consider two systems, $Ax^{(1)} = b^{(1)}$ and $Ax^{(2)} = b^{(2)}$.  One step in the CG iteration for the first system is $x^{(1)} = x^{(1)} + \alpha*p^{(1)}$.  Twin CG also does $x^{(2)} = x^{(2)} + \alpha*p^{(2)}$ with the same $\alpha$ as for the first system.  Similarly, the other CG steps have the same constants for both right-hand sides.  

This give us solutions for all right-hand sides
\begin{equation} \label{Eq:TwCGpoly}
    \hat x^{(i)} = p_1(A)b^{(i)},
\end{equation}
where $p_1$ is the polynomial for the first system.  This differs from Equation~(\ref{Eq:CGpoly}) in that all systems use $p_1$.  

The residual polynomial helps explain why this is effective.  For the second right-hand side, the residual polynomial will be the same as for the first.  So if $r^{(1)} = \pi^{(1)}(A)b^{(1)}$, then also $r^{(2)} = \pi^{(1)}(A)b^{(2)}$.  The polynomial $\pi^{(1)}$ needs to be small at the eigenvalues of $A$ in order for the first system to converge, and this makes the second system converge also.

\begin{algorithm}[h!]
\caption{Twin Conjugate Gradient}
\label{alg:twincg}
\begin{algorithmic}[1]
\State Let $nrhs$ be the number of right-hand sides.  $B$ is the $n$ by $nrhs$ matrix with the right-hand sides as columns.  Columns of $X$ contain the approximate solutions (initially all zeros).
 The first columns of $P$, $AP$ and $R$ are denoted as $p_1$, $ap_1$ and $r_1$.
\State $R \gets B$, \ $P \gets R$, and $rdr \gets r_1^T r_1$
\For{$j = 1, 2, \dots$ until convergence}
    \State $AP \gets A*P$
    \State $\alpha \gets \frac{rdr}{p_1^T ap_1}$
    \State $X \gets X + \alpha P$
    \State $R \gets R - \alpha A P$
    \State $rdrold \gets rdr$ and $rdr \gets r_1^T r_1$
    \State $\beta \gets \frac{rdr}{rdrold}$
    \State $P \gets R + \beta P$
\EndFor
\end{algorithmic}
\end{algorithm}

Algorithm~\ref{alg:twincg} gives the method.  The code is very simple.  It is efficient in that most operations can be done with matrices instead of vectors.  This makes it extremely parallelizable.  Also, all dot products are eliminated except for the first right-hand side. 
The reduction of dot products and the blocking of operations are keys for effectiveness in high-performance computing, but a study of this is beyond the scope of this paper.

{\it Example 2.} 
The matrix and right-hand sides are the same as for Example 1.  The residual norm convergence tolerance is $rtol = 10^{-10}$. Twin CG is applied, and the convergence for the four right-hand side systems is shown in the bottom of Figure~\ref{fig:firstex}.  There is some variation, but all systems end up converging together.  
For Table~\ref{Tab:Ex2}, which has the main costs, we increase the number of right-hand sides to 20.  The vector operations category includes length $n$ daxpy's and dot products (including norms).  The reduction in dot products is dramatic, by a factor of almost 20.  For the stopping test for Twin CG, the residual norm of the first right-hand side is checked every iteration.  Then if it has converged, the others are checked one at a time with checking stopped when one has not converged.  These residual norm checks are included in the dot product count for Twin CG.

As mentioned earlier, Twin CG blocks most operations, meaning it handles all $x$, $r$ and $p$ vectors together in one matrix.  Only missing from block operations for Twin CG are the two dot products needed each iteration for finding $\alpha$ and $\beta$.  The Table~\ref{Tab:Ex2} category ``block vector op's" counts all vector operations whether they are blocked or not, but only counts one operation if it can be performed for all systems together.  So Steps 6, 7 and 10 in the Twin CG algorithm count just one.  Meanwhile for regular CG, each system has its own parameter, and so these steps are done separately and each is counted.  Twin CG has a big advantage in this category.  This count does not include the matrix-vector products; they can be done together for all right-hand sides at each iteration for both regular CG and Twin CG.

\begin{table}[t!]
\caption{Example~2: Comparison of expenses for regular CG versus Twin CG for 20 right-hand sides. }

\vspace*{-3pt}
\begin{center}
\begin{tabular}{|c|c|c|c|c|} \hline\hline
method          &  MVP's        & vector op's   & dot products  & block vector op's  \\ \hline \hline
CG              & 23{,}600      & 118,000       & 47,200        & 118,000   \\ \hline
Twin CG         & 23,880        & 74,156        & 2516          & 6098      \\ \hline    
\hline
\end{tabular}
\end{center}
\label{Tab:Ex2}
\end{table}

\begin{figure}[t!]
\begin{center}
\includegraphics[width=5.1in]{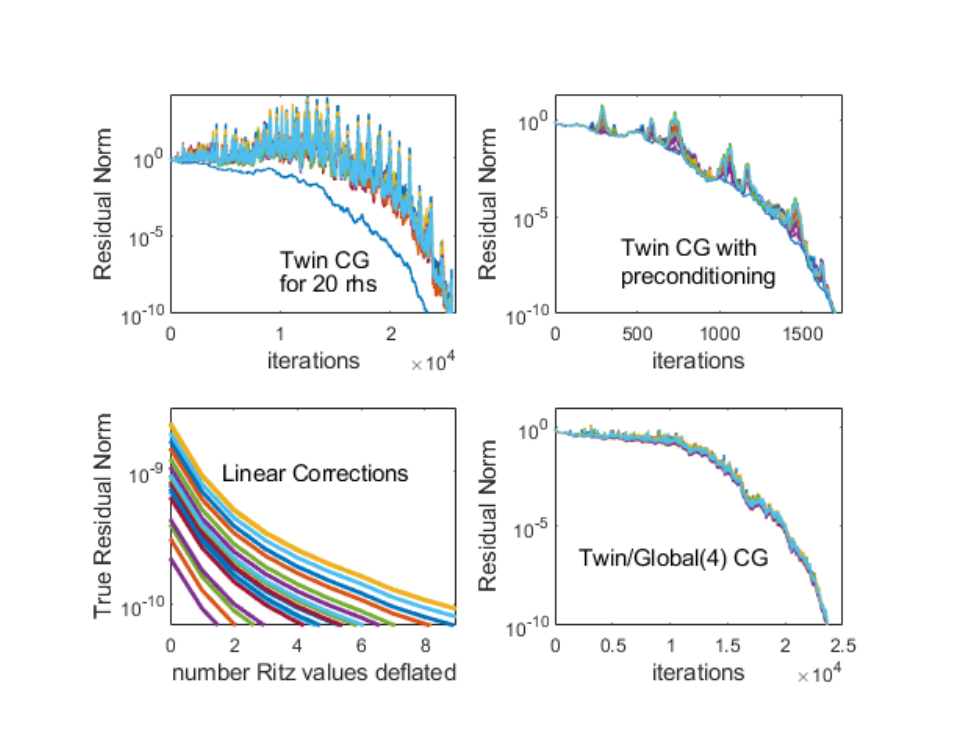}
\end{center}

\vspace*{-25pt}
\caption{\label{fig:BiHarm}  Example 3: Biharmonic matrix of size $n=40,000$.  The upper left part of the figure has unpreconditioned Twin CG.  The upper right also has Twin CG applied to preconditioned systems.  The lower left portion has Correction 1 from Section 4 applied after unpreconditioned solution.  Unpreconditioned Twin/Global(4) CG is in the lower right. }
\end{figure}

{\it Example 3.}  We use a matrix from finite difference discretization of the biharmonic partial differential equation $u_{xxxx} + u_{yyyy} = 0$.  Right-hand sides are again random normed to one.  Twenty systems are solved with Twin CG, and the convergence is shown in the upper left part of Figure~\ref{fig:BiHarm}.  The number of dot products is reduced by the twin approach from {942,360} to {53,502}. 

For the upper right part of the figure, preconditioning is added to Twin CG.  For this, incomplete Cholesky is applied with no fill-in after the matrix is shifted by 0.5 (the shift is needed for the factorization to work).  The convergence is then much faster, but Twin CG has about the same  dot product advantage as before.
The two lower parts of the figure will be addressed in Sections 4 and 5.

Next is a symmetric version of a theorem from~\cite{PolyApprInv} for using the same polynomial to solve two right-hand side systems.  Exact arithmetic is assumed.  The theorem shows that the residual norm for a second right-hand side can be bounded using the residual norm of the first.  While this theorem applies to Twin CG, it is less important than in~\cite{PolyApprInv}, since Twin CG can easily be continued if the second system needs more iterations than the first.

\begin{theorem} \label{Thm1}
    Let $A$ be real symmetric, and let two systems be $Ax^{(1)}=b^{(1)}$ and $Ax^{(2)}=b^{(2)}$.  Let $A$ have eigenvectors $z_1, \ldots, z_n$.  Expand the right-hand sides as $b^{(1)} = \sum\beta_i^{(1)} z_i$ and $b^{(2)} = \sum\beta_i^{(2)} z_i$.  Assume the first right-hand side system is solved with CG giving residual vector $r^{(1)}$, and the second system is simultaneously solved with Twin CG.  Then the resulting second residual vector satisfies 
    \[    \|r^{(2)}\| \leq  \left( \max_{i=1\dots n}\bigg|\frac{\beta_i ^{(2)}}{\beta_i ^{(1)}}\bigg|\right) \|r^{(1)}\|.\]
\end{theorem}

The theorem shows that the solution of a twinned system will have accuracy close to that of the first, unless the starting vector of the first has a very small eigenvector component.  For that case, the residual polynomial for the first system does not need to be small at that eigenvalue.  This inaccurate polynomial is likely to only happen if the small component is for one of the smallest or largest eigenvalues.  The residual polynomial will generally stay small in the middle of the spectrum regardless of individual eigenvector components.

The possibility of the first right-hand side having small eigenvector components that was highlighted by Theorem~\ref{Thm1} leads to the next subsection.

\subsection{ Twin/Global CG for skewed right-hand sides}  

We now consider the case just discussed where the right-hand sides are skewed in some way so that they are nearly missing some eigenvector components.  The residual polynomial generated by the first right-hand side system may not be effective at the eigenvalues with missing components.  
One approach for dealing with this situation is to add an extra right-hand side generated randomly and use it as the first right-hand side.  However, another possible approach is given next.

Instead of forming the polynomial with one right-hand side, it can come from Global CG~\cite{Salk06}.  Global methods use several right-hand sides to determine one polynomial.  The global approach started with Global GMRES in~\cite{JbMeSa}.  We note that an equivalent way was independently derived in~\cite{PPArn} by applying GMRES to a double size matrix with two $A$'s on the diagonal.  This was used for determining a polynomial for preconditioning eigenvalue problems.  Since Global CG gives a polynomial based on multiple right-hand sides, it is much less likely to be ineffective at some eigenvalues. 
We give an algorithm and then an example with skewed right-hand sides.

Algorithm~\ref{alg:global} has Twin CG combined with Global CG.  The first few right-hand sides ($ng$ of them) are chosen for the Global portion and the rest are solved with the twin method.  So the global right-hand sides develop the parameters that are used by all right-hand sides.  Note in Steps 2 and 8, there is computation of $rdr$ with the sum of inner products of the global $r_i$ vectors with themselves, while in~\cite{JbMeSa,Salk06} this is denoted as a trace or as a Frobenius inner product.
``Twin/Global(ng) CG" refers to Global CG with $ng$ right-hand sides used to determine the coefficients for Twin CG. 


\begin{algorithm}[h!]
\caption{Twin/Global CG}
\label{alg:global}
\begin{algorithmic}[1]
\State Let $nrhs$ be the total number of right-hand sides and $ng$ be the number of them that are used for the Global CG portion.  $B$ is the matrix with all right-hand sides as columns.  $X$ has approximate solutions of each right-hand side as a column and is $n$ by $nrhs$ with initially all zeros.
The $i$th columns of $P, AP$ and $R$ are denoted as $pi, api$ and $ri$.
\State $R \gets B$, \ $P \gets R$, and $rdr \gets \sum_{i=1}^{ng} r_i^T r_i$
\For{$j = 0, 1, 2, \dots$ until convergence}
    \State $AP \gets A*P$
    \State $pAp \gets \sum_{i=1}^{ng} p_i^T ap_i$, and $\alpha \gets \frac{rdr}{pAp}$
    \State $X \gets X + \alpha P$
    \State $R \gets R - \alpha A P$
    \State $rdrold \gets rdr$, and $rdr \gets \sum_{i=1}^{ng} r_i^T r_i$
    \State $\beta \gets \frac{rdr}{rdrold}$
    \State $P \gets R + \beta P$
\EndFor
\end{algorithmic}
\end{algorithm}

\begin{figure}[t!]
\begin{center}
\includegraphics[width=4.75in]{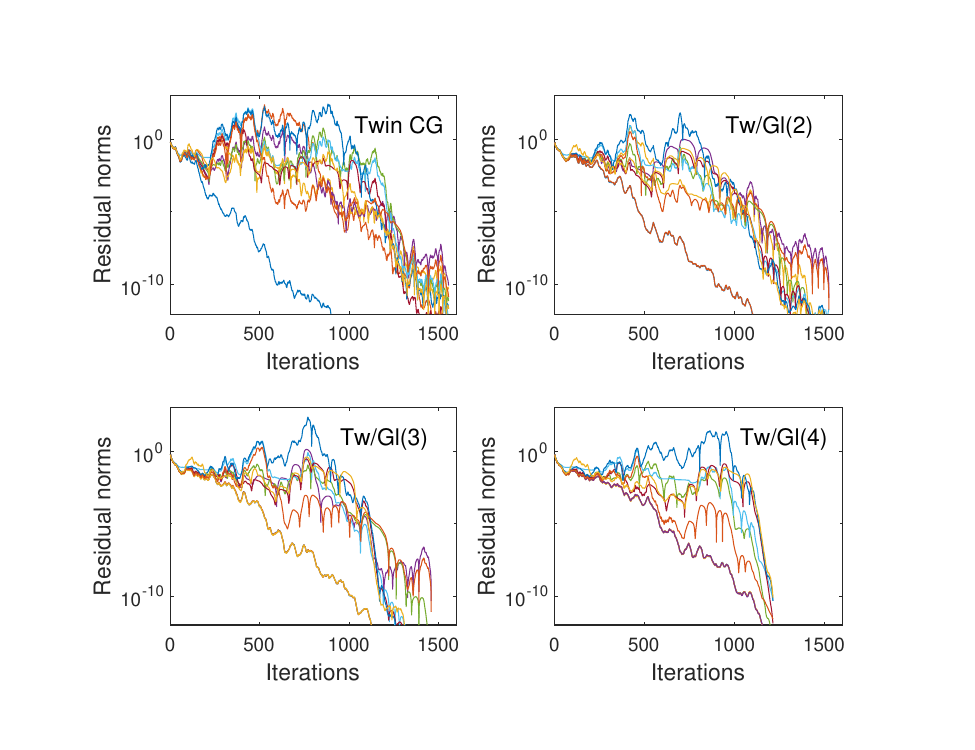}
\end{center}

\vspace*{-30pt}
\caption{\label{fig:skewed} Example 4 with skewed right-hand sides.  Twin CG is compared to Twin/Global CG with 2, 3 and 4 right-hand sides for the global part. }
\end{figure}

{\it Example 4.}
The matrix is the same as for Example 1. There are 10 right-hand sides formed by having entries distributed evenly in a logarithmic sense between $10^{-16}$ and 1.  More specifically, each entry is $10^{-16*rand}$, with $rand$ a random number from the interval $(0,1)$.  Then the vector is normed to one.  This process creates many very small entries. 
Figure~\ref{fig:skewed} has the results for Twin CG in the upper left portion.  The first right-hand side system converges to residual norm below $10^{-10}$ in less than half the iterations as in Examples 1 and 2, because many eigenvector components are insignificant.  The other nine right-hand sides are slower, all converging by iteration 1557 (compared to 1188 iterations for Twin CG with 10 random normal right-hand sides).  
The polynomial from the first right-hand side does not need to be small at some eigenvalues in order for the first system to converge to $10^{-10}$.  However, as the iteration is continued, eventually this polynomial does deal with these eigenvalues and thus finally pushes the other right-hand side systems to converge.  
Next, the other three parts of the figure have Global CG generating the parameters and thus the polynomial.  The global portions have two, three and four right-hand sides.  Results improve as the global part has more right-hand sides.  This is especially true with four global right-hand sides, which mostly negates the effect of the skewed right-hand sides.  In testing with other right-hand sides generated the same way, the number of global right-hand sides needed varies somewhat due to the random nature of the right-hand sides.


The next theorem about Twin/Global CG follows quickly from Theorem~\ref{Thm1}, using that each of the Global systems has converged to $rtol$.

\begin{theorem} \label{ThmGl1}
    Let $A$ be real symmetric, and let the $ng$ systems used by Global CG be $Ax^{(1)}=b^{(1)}$  through $Ax^{(ng)}=b^{(ng)}$ and another system be $Ax^{(k)}=b^{(k)}$.  Let $A$ have eigenvectors $z_1, \dots z_n.$  Expand the right-hand sides as $b^{(1)} = \sum\beta_i^{(1)} z_i$, and similarly for the others.  Apply Global CG until all of its $ng$ right-hand side systems reach residual norm below $rtol$.  The $k$th system is simultaneously solved with Twin CG.  The resulting $k$th residual vector satisfies 
    \[    \|r^{(k)}\| \leq  \min_{g=1\dots ng}\left( \max_{i=1\dots n}\bigg|\frac{\beta_i ^{(k)}}{\beta_i ^{(g)}}\bigg|\right) rtol.\]
\end{theorem}

The bound given by Theorem~\ref{ThmGl1} will be large if each of the right-hand sides has a very small eigencomponent (a small $\beta_i ^{(g)}$ for each $g=1\dots ng$).  The actual residual norm of the $k$th system that is twinned with the first $ng$ systems might be much better than this bound.  This is because the Global CG residual polynomial will not be large at an eigenvalue unless all $ng$ right-hand sides have a small corresponding eigencomponent.  The next theorem uses this idea to give a theorem with a better bound for this case of each global right-hand side having small eigencomponents (but not all corresponding to the same eigenvalue).   It has a max of global right-hand side eigencomponents, and so for effectiveness, only one global right-hand side needs to not have a small component for a specific eigenvector.  Again exact arithmetic is assumed for the theorem.  

\begin{theorem} \label{ThmGl2}
     Let the setup and assumptions be the same as in Theorem 2.  Let $s$ be the vector with i$th$ component $\sigma_i$ defined as 
    \[ \sigma_i = \frac{|\beta_i^{(k)} |} {\max_{g=1\dots ng} |\beta_i^{(g)}|}.   \]
     The $k$th residual vector satisfies 
    \[    
    \|r^{(k)}\| \leq  \|s\| rtol.
    \]
\end{theorem}

\begin{proof}
For the $g$th global right-hand side,  $r^{(g)} = \sum\beta_i^{(g)} \pi(\lambda_i) z_i .$
Since $\|r^{(g)}\| < rtol$, $|\beta_i^{(g)} \pi(\lambda_i)| < rtol $, for each $i$.  Since this holds for all global right-hand sides, and the same residual polynomial $\pi$ is used for all of these right-hand sides,
\begin{equation} \label{t3a}
    \Bigl(\max_{g=1\dots ng} |\beta_i^{(g)}| \Bigr) |\pi(\lambda_i)| < rtol. 
\end{equation}    
For twin right-hand side $k$, 
\[ r^{(k)} = \sum_{i=1}^n\beta_i^{(k)} \pi(\lambda_i) z_i = \sum_{i=1}^n\left(\frac{\beta_i^{(k)}}{\max_{g=1\dots ng}|\beta_i^{(g)}|}\right) \Bigl(\max_{g=1\dots ng}|\beta_i^{(g)}|\Bigr)  \pi(\lambda_i) z_i.  \] 
Using Equation~(\ref{t3a}), and that the $z_i$'s are an orthonormal basis,
\[ \|r^{(k)}\| \leq \sqrt{\sum_{i=1}^n\left(\frac{\beta_i^{(k)}}{\max_{g=1\dots ng}|\beta_i^{(g)}|}\right)^2  (rtol)^2} = \|s\| rtol \] 
\end{proof}

{\it Example 5.}  To support Theorem 3, we perform 10 tests with the matrix from Example 2.  Each test has 100 right-hand sides including the first four used for the Global portion.  First, the value of $\|s\|$  is computed for all the non-global right-hand sides.  This value is surprisingly consistent, ranging between 87.6 and 99.8.  However the actual effect on convergence is much less than this.  To show this, the Twin/Global(4) iteration is stopped when the global systems converge to residual norm below $10^{-10}$, then we check the other systems.  The highest residual norm for all the systems is $5.0*10^{-10}$.  For most of the tests (six of the ten) the highest of the 96 residual norms is below $1.3*10^{-10}$.  So the actual results are better than the bound from Theorem 3. 

\section{ Automatic Stability Control}

The conjugate gradient method has significant roundoff error, but can still deliver accurate solutions.  This has been studied extensively (a few of the many references are~\cite{GrSt,Gr97,GuSt,MeSt}).  
Even though Twin CG uses the same polynomial for all right-hand side systems, the roundoff error can affect the twinned right-hand sides differently from the first.
If an eigenvalue is outstanding from the rest of the spectrum, there is instability from steep polynomial slope that makes the use of the polynomial in Equation~(\ref{Eq:TwCGpoly}) ill-conditioned.
However, Twin CG self-corrects due to roundoff error.  So, remarkably, roundoff error is essential to the success.   
This is demonstrated next with a matrix that has one very outstanding eigenvalue.

\begin{figure}[t!]
\begin{center}
\includegraphics[width=4.75in]{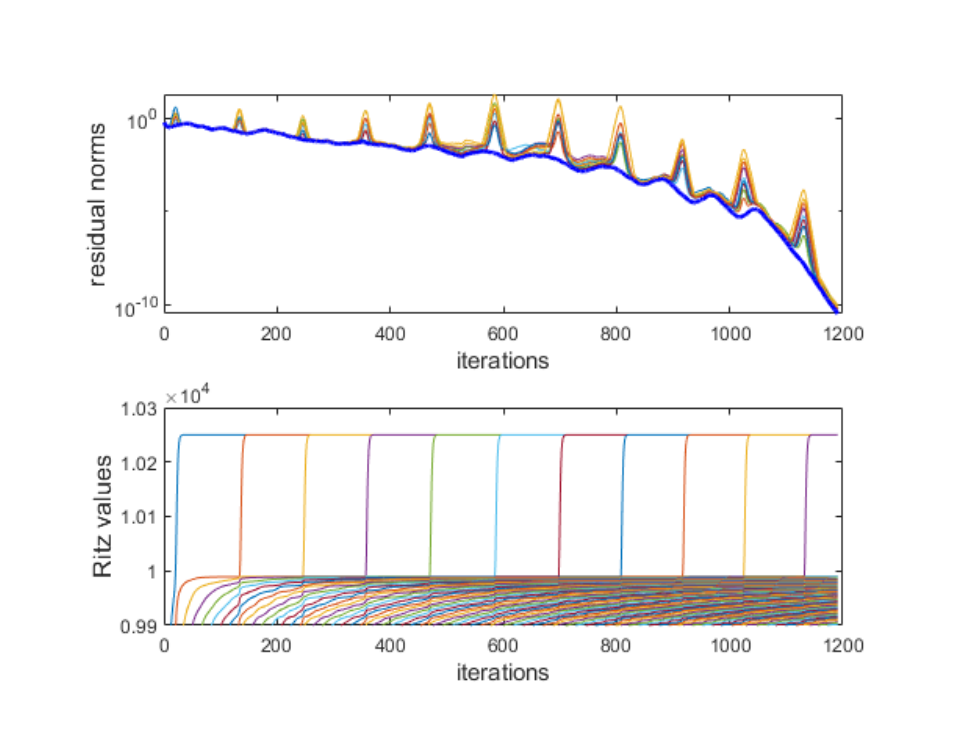}
\end{center}

\vspace*{-30pt}
\caption{\label{fig:spikes} Example 6 matrix with one outstanding eigenvalue.  Twin CG is run with ten right-hand sides.  The top of the figure has the residual norms with spikes for all but the first right-hand side system.  The bottom shows the arrival of extra copies of the large eigenvalue at $10{,}250$.  Spikes come down when these copies arrive. }
\end{figure}

{\it Example 6.}  $A$ is diagonal with entries  {\bf $0.1, 0.2, \ldots 0.9$, $1, 2, 3, \ldots 9990,10250$}.  Solution of ten systems with the Twin CG method is shown in the top half of Figure~\ref{fig:spikes}.  The first right-hand system has some hills in the residual norm convergence curve, but the other systems have spikes.  In spite of this jagged convergence, these other systems always catch up and all systems converge at about the same iteration.

As discussed by Paige~\cite{Paige71} (see also~\cite{Pa76,Pa,Sa11}), the symmetric Lanczos algorithm that underlies CG produces extra copies of outstanding eigenvalues. 
The bottom part of Figure~\ref{fig:spikes} shows the Ritz values at each iteration for the largest part of the spectrum.  Ritz values keep converging to the eigenvalue at {10,250}.  
After a new copy of the large eigenvalue arrives around iteration 140, the slope of the residual polynomial becomes zero at the eigenvalue.  Then the residual norm spikes that were caused by roundoff error go down.  
However, this is not a permanent fix.  As the polynomial degree gets larger and the slope of the polynomial becomes steep very near to the eigenvalue, new spikes develop in the residual norm convergence curves.  Then a third copy of the eigenvalue arrives, and this makes the polynomial flatter in the area around the eigenvalue.  Again the spikes go down.
 
\begin{figure}[t!]
\begin{center}
\includegraphics[width=4.25in]{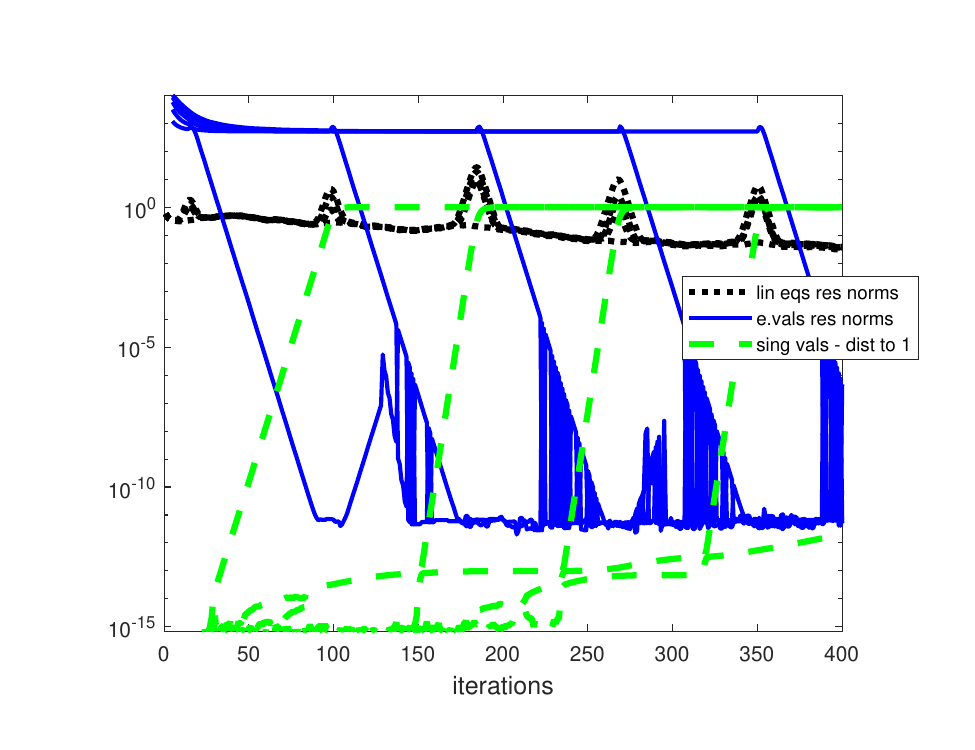}
\end{center}

\vspace*{-25pt}
\caption{\label{fig:famous} For the Example 6 matrix with an outstanding eigenvalue, linear equations residual norms (dotted lines) and eigenvalue residual norms for copies of the large eigenvalue (solid lines) are shown.  Distance to 1 of the smallest five singular values (dashed lines) indicates beginning development of new copies. }
\end{figure}

Extra copies of the large eigenvalue arrive about every 110 iterations, and in the figure this always corresponds to the spikes starting to come down.  Figure~\ref{fig:famous} has the spiked linear equations residual norms  for the first 400 iterations.  Also given are eigenvalue residual norms that show the convergence of copies of the outstanding eigenvalue.  And the figure has the pre-emergence of these copies indicated with the distance from 1.0 of singular values of the matrix with columns spanning the subspace.  
Paige~\cite{Paige71,Pa} showed that loss of orthogonality is associated with an extra copy arising.
This figure helps explain the reliability of the arrival of Ritz values, that the next copy is beginning to develop (shown by singular values) as the previous one converges.

Summing this up, Figure~\ref{fig:famous} helps explain the heuristic that is given next, that as an extra one copy of the big eigenvalue is converging, the next is developing.  
So this copy comes when it is needed.  

\begin{heuristic}
    Extra copies of eigenvalues occur when needed to bring down instability spikes.  
\end{heuristic}

\begin{figure}[t!]
\begin{center}
\includegraphics[width=4.25in]{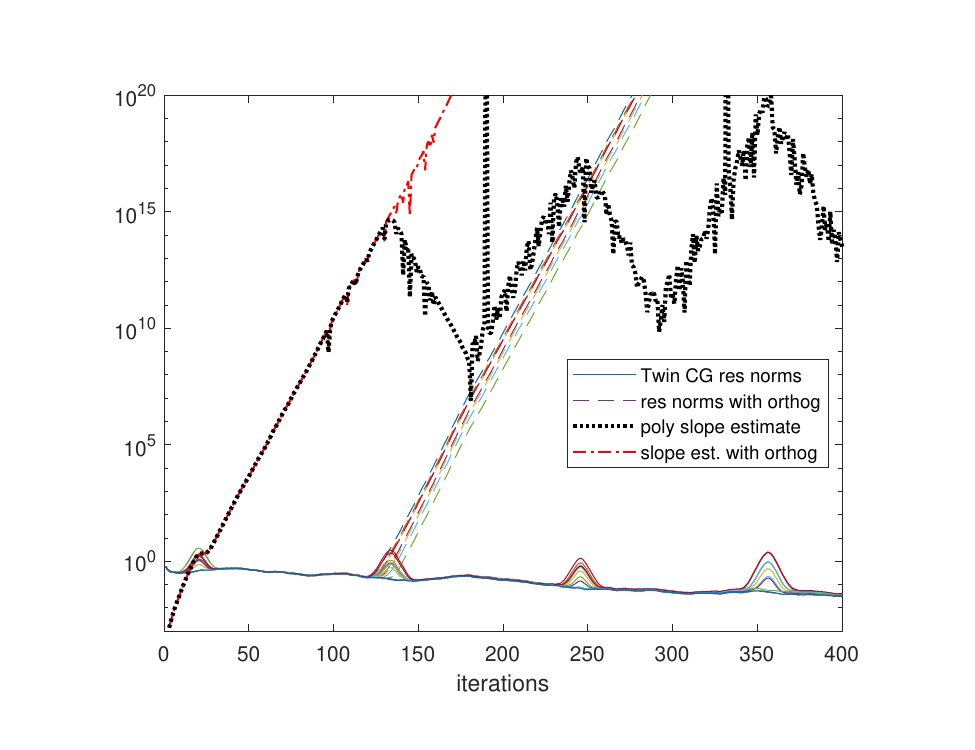}
\end{center}

\vspace*{-25pt}
\caption{\label{fig:slopes} Example 6 matrix with one large eigenvalue: Twin CG residual norms are shown (solid lines) along with an estimate of the slope of the $\pi$ polynomial near to the large eigenvalue (black dotted line).  The slope goes down when a new copy of the large eigenvalue appears and this brings down the residual norm spikes.  With full reorthogonalization, the slope estimate keeps increasing (red dash-dot line) and the residual norms do not come down from the spikes around iteration 133.  }
\end{figure}

Figure~\ref{fig:slopes} has a demonstration of the improvement in conditioning of the polynomial at the large eigenvalue due to the arrival of new copies of the eigenvalue.  
We give an estimate of how fast the polynomial is changing near the eigenvalue with 
\begin{equation} \label{Eq:SlopeEst}
    slope \ estimate \equiv \frac{\pi(10250(1+10^{-14})) - \pi(10250)}{10250*10^{-14}}.  
\end{equation}
So this slope estimate in Equation~(\ref{Eq:SlopeEst}) for the residual polynomial attempts to give some idea of the slope not at the eigenvalue (which becomes zero) but near it.
This estimate (dotted line in Figure~\ref{fig:slopes}) increases until iteration 133, which is also the point that the residual norm spikes are at their peak.  At iteration 134, the Ritz value that will become the second copy of the large eigenvalue goes above the value of the second eigenvalue and starts toward its target.  The $slope \ estimate$ then comes down, as do the residual norm spikes.  Continuing the iteration, the $slope \ estimate$ goes up and down, but generally trends up, so it does not give a complete picture on stability. 

Figure~\ref{fig:slopes} also has results with full reorthogonalization applied to the CG iteration.  Now the $slope \ estimate$ (dash-dot red line) keeps going up.  The residual norms head upward at the same point that the spikes appear around iteration 133 for regular Twin CG, but now they don't come down.  They head up rapidly.  With reorthogonalization, there are no extra copies of the big eigenvalue that are needed for stability.

The method given in~\cite{PolyApprInv} was tested for CG.  If the polynomial is recomputed and applied using roots at every iteration, the residual norms have the same roundoff error spikes and corrections as for Twin CG.  This indicates that the roundoff spikes are not due to how the polynomial is being implemented, but instead due to ill-conditioning of the polynomial.  

The self-correcting stability of Twin CG is surprising and noteworthy.  However, it can struggle when there are many outstanding eigenvalues.  The next two sections have different fixes for this.

\section{Added Stability Control}

In this section, we give three corrections that can be applied if all right-hand sides do not converge for Twin CG.

The first correction is due to the observation that the error in the spikes in Twin CG is usually in the direction of eigenvectors corresponding to a few outstanding eigenvalues.  If these eigenvalues can be deflated from the solution, the error can be quickly corrected in many cases.  This is done by applying a linear factor $(I - \frac{1}{\theta_{ie}} A)$ to the residual vectors, where $\theta_{ie}$ is an outstanding Ritz value.  The corresponding change can be made to the approximate solutions.  Each linear factor reduces error in that eigenvalue component of the residual norm.

Correction One is only considered for the symmetric positive definite case.  For indefinite matrices, linear factors may help on one side of the origin but cause an increase in the error on the other side (see~\cite{PPIndef} for methods dealing with the indefinite matrices in the case of polynomial preconditioning).  Similarly, we only use the linear factors for eigenvalues in the outer half of the spectrum to avoid blowing up the eigenvector components corresponding to larger eigenvalues. 

The second correction is to apply Twin CG a second time to the remaining systems that have not converged after Correction One.  The system with the highest residual norm is used as the base system.  Then if needed, Correction Three is to apply CG separately to each unconverged system.  These are given in Algorithm~\ref{alg:Corr}.

\begin{algorithm}[h!]
\caption{Twin CG with Three Stability Corrections}
\label{alg:Corr}
\begin{algorithmic}[1]
    \State {\bf Twin CG.}  
    Run Twin CG with the following convergence test:  Let the maximum iterations be $jmax$, the tolerance be $rtol$, and the percent of extra iterations beyond convergence of the first system be $perex$.  Check when $ \| r^{(1)}\| < rtol $ for the first time, and denote this as iteration $j1$.  Then stop Twin CG when $max \| r^{(i)} \| < rtol$ or when the next iteration would have $j > jmax$ or $j > perex*j1 + 1$.  Along the way, save the approximate solutions to all right-hand sides corresponding to the lowest $max \| r^{(i)} \|$, so the correction steps can start from there if needed.
    \State {\bf Correction One } 
    Assume the matrix is positive definite (if not SPD, go to the next correction). 
    Work with only the right-hand side systems that have not fully converged.
    Choose $nev$, the number of Ritz values for correction.  Compute the Ritz values from the CG iteration (~\cite{Sa03}, Section 6.7.3). 
    Choose the $nev$ most outstanding Ritz values: for those that are greater than half of the largest $\theta_1$, order them by the sum of distances from their two neighbors, then pick the first $nev$ of them.  Note we also recompute the residual vectors for each system rather than using the residuals from Twin CG.  These are placed in $R$ (similarly $X$ and $B$ below only have the unconverged ones).  
    \begin{enumerate}[label=\alph*)]
     \For{$ie = 1, 2, \dots$ $nev$ or until systems converge} 
     \State   $X \gets X + \frac{1}{\theta_{ie}}*R$
    \State  $R  \gets B - A*X$
    \EndFor
    \end{enumerate}

    \State {\bf Correction Two } 
    Order the right-hand side systems with descending residual norms.  Apply Twin CG to all systems that have not yet converged.
    \State {\bf Correction Three}
    Apply standard CG to each remaining  unconverged systems (not a twin approach). 
\end{algorithmic}
\end{algorithm}

Part c) of Step 2 in Algorithm~\ref{alg:Corr} is equivalent to $R \gets R - \frac{1}{\theta_{ie}}*A*R$, but the formula in Part c) gives the true residual.

{\it Example 3 (cont.)} 
The biharmonic matrix in Example 3 is ill-conditioned enough that the actual residual norm accuracy does not match what is shown in the upper left part of Figure~\ref{fig:BiHarm} for the Twin CG residual norms in the unpreconditioned Twin-CG iteration.  The actual residual norms at the end are as high as $2.3*10^{-9}$.  The lower left of Figure~\ref{fig:BiHarm} shows Correction One with nine linear deflation factors applied.  All residual norms go below $10^{-10}$, and these are the true residual norms.  The preconditioned linear equations in the upper right of the figure could similarly have the accuracy improved.

\begin{figure}[t!]
\begin{center}
\includegraphics[width=5.in]{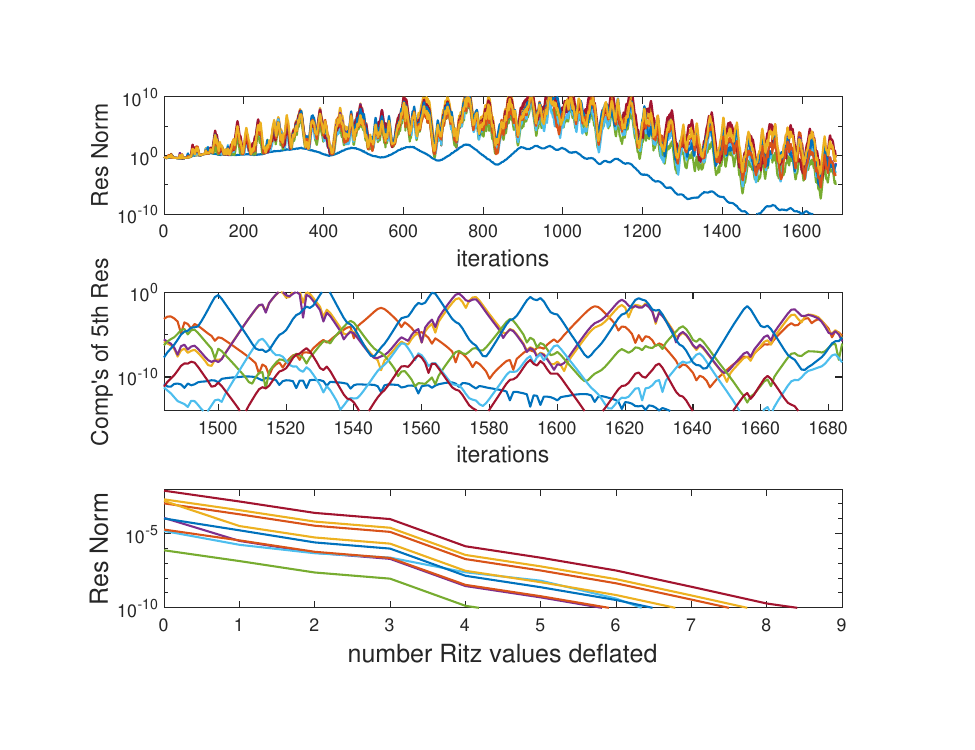}
\end{center}

\vspace*{-38pt}
\caption{\label{fig:Corr1} The matrix is for Example 7 and has seven outstanding eigenvalues.  Twin CG convergence is shown in the top part of the figure.  The middle has residual norm eigenvector components corresponding to the eight largest eigenvalues for the fifth right-hand side system.  Correction One is in the bottom of the figure.}
\end{figure}


{\it Example 7.} 
We use a diagonal matrix with diagonal entries $10^{-6}, 10^{-5}, 10^{-4},$ $10^{-3}, 10^{-2}, 10^{-1}, 1, 2, 3, \ldots 4984, 5900, 6800, 6900, 7000, 7500, 8000, 8500 $.  There are 10 random right-hand sides.  This matrix has enough outstanding large eigenvalues and a high enough degree polynomial needed that the first right-hand side converges well before the others make it.
This can be seen in the top of Figure~\ref{fig:Corr1} as the first right-hand side system hits residual norm below $10^{-10}$ at iteration 1464, while the others lag way behind and are not close to converging even when the iteration goes 15\% further ($perex = 15$ in Algorithm~\ref{alg:Corr}).  

Unlike in Example 6 where spikes for one eigenvalue were automatically fixed, this example always has some eigenvalues giving spikes.  The middle part of Figure~\ref{fig:Corr1} shows the sizes of eigenvector components of the fifth right-hand side residual vector for the last 200 iterations.  These eigenvector components are those associated with the eigenvectors corresponding to the largest eight eigenvalues.  They spike up and then come down when extra copies for their eigenvalue arrive, but as mentioned, they do not all come down together.  

Correction One is applied to the nine unconverged systems starting with where they were at iteration 1646 of Twin CG (this is the point that has the lowest max residual norm).  As shown in the bottom part of the figure, this is very effective.  Only 9 linear factors are needed for all systems to converge.


\begin{figure}[t!]
\begin{center}
\includegraphics[width=5.1in]{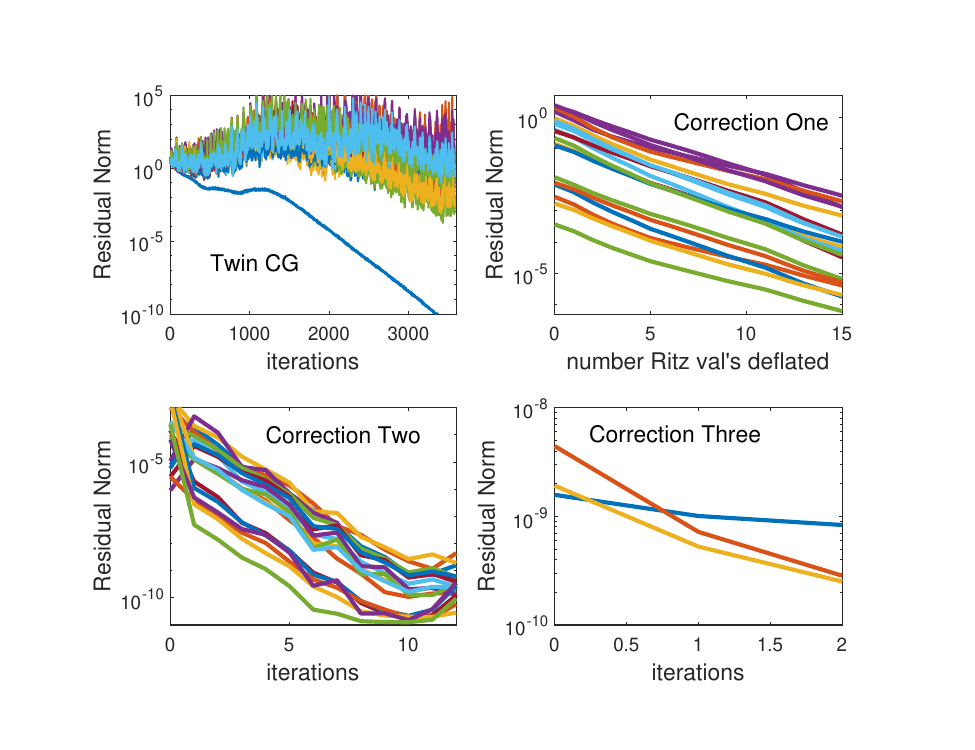}
\end{center}

\vspace*{-30pt}
\caption{\label{fig:PPoisson} Example 8: The matrix is Pres\_Poisson of size $n=14{,}822$.  Twin CG is followed by the three correction steps of Algorithm~\ref{alg:Corr}.}
\end{figure}

{\it Example 9.} The matrix is Pres\_poisson from the SuiteSparse Matrix Collection.  It has size $n=14{,}822$ and is positive definite with condition number $2.0*10^6$.  The residual norm tolerance for this example is $rtol = 10^{-9}$ due to the ill-conditioning.  Twenty random right-hand sides of norm one are used.  The top left of Figure~\ref{fig:PPoisson} shows the convergence of Twin CG run for $perex = 15$, so the other right-hand sides go $15\%$ further after the first right-hand side converges.  However, they are far from converging even with these extra iterations.  The upper right portion of the figure has Correction One using 15 Ritz values.  There is good progress (they would converge further if more Ritz values were used, but it turns out going to the next phase is better).  The lower left of the figure shows convergence of Twin CG with the worst residual norm system as the first one (again going $15\%$ beyond when this first converges but saving the best iteration).  Three of the systems do not converge, but Correction Three with separate conjugate gradient methods applied to each of the three right-hand sides finishes these up in two iterations.

There are other examples where the earlier phases struggle and the Correction Three phase is needed more.  However, perhaps such difficult cases should be handled as suggested in the next section with a hybrid Twin and Global method.

\section{Global CG Stability Control}

Twin CG was combined with Global CG in Subsection 2.3, Algorithm~\ref{alg:global}.
The Global CG portion uses several right-hand sides to develop the coefficients for the other right-hand sides. 
Now we show that this method can fix even severe stability problems.  

The dot products and other costs for the global part are the same as for solving these right-hand sides separately with CG.  Meanwhile, solving the other systems uses no dot products.  For $nrhs$ total right-hand sides and $ng$ used for Global, the dot products per iteration are $2 * nrhs$ for CG, 2 for Twin CG, and $2*ng$ with Twin/Global.  For example, with four right-hand sides for the Global part, Twin/Global(4) has 8 dot products per iteration no matter how many total right-hand sides are solved.   However, while dot products go up for Twin/Global compared to Twin, block operations do not.  Steps 6, 7 and 10 of Algorithm~\ref{alg:twincg} that can be blocked for Twin CG can also for Twin/Global in Algorithm~\ref{alg:global}.  

{\it Example 3 (cont.)} Twin/Global(4)\thinspace CG is applied to the biharmonic matrix.  Results are in the lower right portion of Figure~\ref{fig:BiHarm}. The first four right-hand sides determine the iteration, and this improves the slower convergence of the subsequent right-hand sides seen in the upper left part of the figure.  Now all the right-hand sides converge together.


\begin{figure}[t!]
\begin{center}
\includegraphics[width=4.5in]{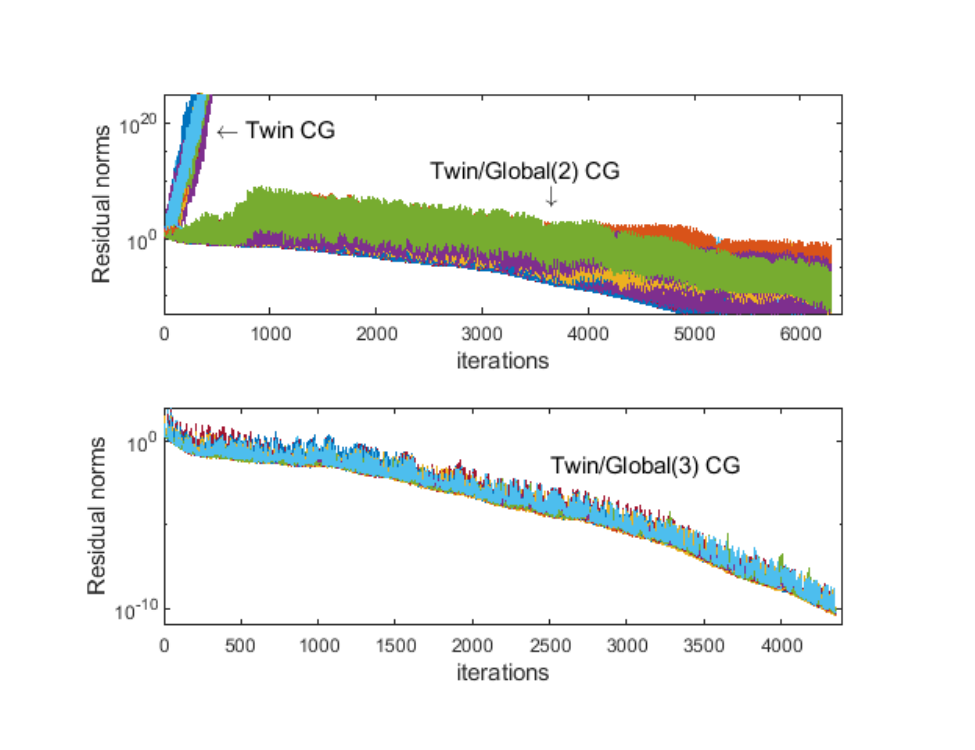}
\end{center}

\vspace*{-30pt}
\caption{\label{fig:global} Example 9 with matrix Crankseg\_1.  Convergence of Twin/Global CG is given for twenty right-hand sides.  The top shows that the residual norms for Twin CG grow dramatically (except for the first right-hand side).  But with Twin/Global(2), so with Global CG applied to the first two right-hand sides, all systems converge.  The bottom part has more rapid convergence with three Global vectors. }

\end{figure}

{\it Example 10.}  Twin/Global CG is used for twenty random right-hand sides with the matrix Crankseg\_1 from SuiteSparse of size $n=52{,}804$.  The spectrum is extreme with 99\% of the spread a large gap.  There an eigenvalue at $4.9*10^{10}$, and then the rest of the spectrum goes from $1.0*10^2$ to $4.5*10^{8}$ with gaps in that portion also.
Figure~\ref{fig:global} shows that Twin CG without the global part diverges very rapidly.  The three corrections mentioned in the previous section cannot fix this.  However with the first two right-hand sides used for global, all right-hand sides do converge.  Then with three global right-hand sides in the bottom of the figure, the results are less jagged and convergence is faster.

\begin{figure}[t!]
\begin{center}
\includegraphics[width=4.9in]{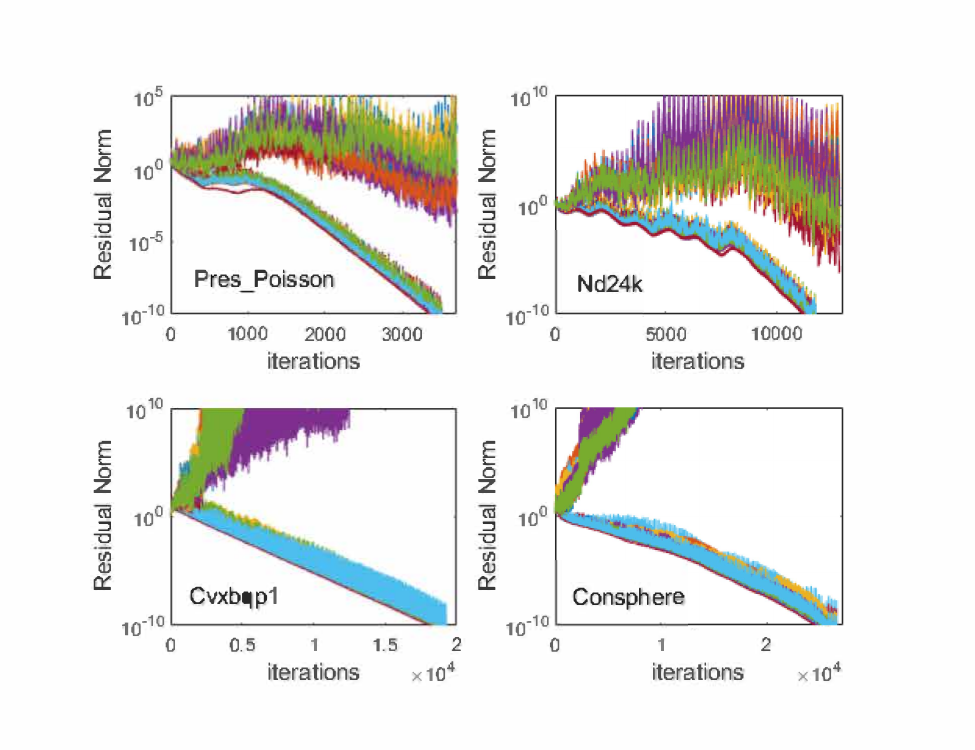}
\end{center}
\vspace*{-30pt}
\caption{\label{fig:TwGl4}  Example 10: Twin CG and Twin/Global(4) CG are compared for four matrices from SuiteSparse.  The residual norm curves that head down are for the first right-hand sides of Twin CG and all the right-hand sides for Twin/Global.  The curves that separate and head up are from the second through twentieth right-hand sides of Twin CG. }
\end{figure}

{\it Example 11.} 
Four matrices from SuiteSparse are tested, Pres\_Poisson, Nd24k, Cvxbqp1 and Consphere.  The first one was also in Example 8.  These are of sizes $n=14{,}822$, $72{,}000$, $50{,}000$ and $83{,}334$.
These matrices were chosen because CG converges, but Twin CG has serious stability problems.  
There are 20 right-hand sides.  
Twin CG is compared to Twin/Global(4).  In the top two parts of Figure~\ref{fig:TwGl4}, Twin CG struggles but will eventually converge (not shown in the figure).  Meanwhile, Twin/Global has all right-hand sides converging almost together.  For the bottom two parts of the figure, Twin CG diverges rapidly, but Twin/Global works very well.  All right-hand sides converge soon after the first system.

\begin{figure}[t!]
\begin{center}
\includegraphics[width=4.9in]{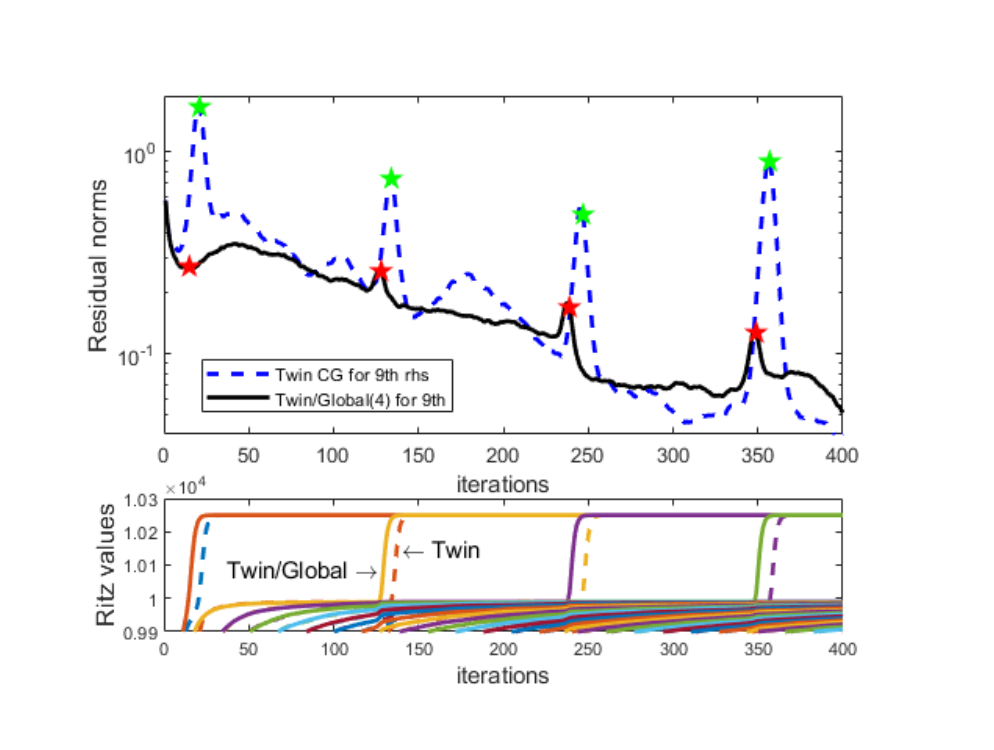}
\end{center}
\vspace*{-30pt}
\caption{\label{fig:SpikesStars} Example 11: For the matrix with one big eigenvalue, the top part shows the residual norm convergence of the ninth right-hand side system with Twin CG (dashed line) and with Twin/Global(4) CG (solid line).  
The stars indicate when an extra copy of the big eigenvalue goes above 9991.  
The bottom part of this figure shows the Ritz values above 9900.  Extra copies converge toward the large eigenvalue at 10250.  These copies appear faster for Twin/Global (solid lines) than for Twin (dashed lines).}
\end{figure}

Using Global along with Twin CG has corrected stability for all problems we have tried.  It is remarkably effective even for extreme matrices (with gaps in the spectrum and outstanding eigenvalues).  The next example gives some explanation for this performance.  

{\it Example 11.} We go back to the matrix from Example 6 that has one outstanding eigenvalue.  While Global is not needed (Twin CG self-corrects), this example shows that Global reduces instability spikes.  This reduction of spikes prevents the severe error (possibly incurable) seen for Twin CG in the last two examples.  For this matrix, Twin and Twin/Global(4)\thinspace CG are run with 10 right-hand sides.  The top part of Figure~\ref{fig:SpikesStars} has convergence for the ninth right-hand side, chosen because it has the highest spikes with the Global approach.  Both methods begin to develop spikes at roughly the same points, but with Twin/Global these spikes come down much quicker.  The bottom of the figure shows the Ritz values above 9900 (recall the largest eigenvalues besides 10,250 are $9990, 9989, 9988\ldots$).  Twin CG Ritz values are dashed lines and Twin/Global are solid lines.  With the Global approach, there is quicker arrival for each copy of the large eigenvalue at {10,250}.  Stars are added to the top part of the figure showing the point at which the extra copy of this eigenvalue goes above 9991.  Note these stars correspond closely with the point that the spike begins to go down.  The conclusion is that extra copies reduce the slope of the underlying polynomial near the large eigenvalue and keep down the roundoff error, and Global produces these extra copies sooner.   

The global portion of Twin/Global(4) CG uses four right-hand sides in generating the CG parameters for the other right-hand sides.  We test using each of these four as starting vector for Twin CG (the first one has already been used in Figure~\ref{fig:SpikesStars} and Example 6).  The first extra copy of the large eigenvalue arises (above 9991) at iterations 134, 128, 125 and 133, while this is at iteration 128 for Global.  Global is not faster than all the individual cases, but it does lean toward the faster side.  Next, still using the four different first right-hand sides for Twin CG, there are spikes starting at approximately iterations 123, no spike, 118, and 124.  The Global spike is at iteration 123, so it occurs on the slower side.  

We have observed this for other examples also, that for Global there is less of a gap between spikes starting and occurrence of copies of eigenvalues.  This leads to the following heuristic for why Global is able to control stability for Twin CG.

\begin{heuristic}
    Extra copies of outstanding eigenvalues tend to occur sooner for Global, but Global spikes do not come correspondingly earlier.  Thus spikes are damped down better in the Global approach.
\end{heuristic}

{\it Example 12.} 
We give a very simple example that illustrates Heuristic 2.  The matrix is 3 by 3 diagonal with $1, 3, 5$ on the diagonal.  With $b^{(1)} = \frac{[ 1 \  1 \  1]^T}{\sqrt{3}}$,  and taking two iterations of CG, the residual polynomial is quadratic with roots at 1.37 and 4.63.  The slope of this polynomial at the big eigenvalue 5 is 0.63.  Next, let the second right-hand side be $b^{(2)} = \frac{[ 0.1 \  -0.1 \  1]^T}{\sqrt{1.02}}$.  This vector leans toward the eigenvector corresponding to the eigenvalue at 5.   If Global CG is applied to these two right-hand sides for two iterations, there is again a quadratic residual polynomial produced.  Now the roots are at 1.39 and 4.89, and the slope at the big eigenvalue is 0.55.  
So Global is helpful for the better stability goal of quickly finding the eigenvalue at 5 and eventually extra copies of it.  However an increase in the slope does not come along with this.  So this follows Heuristic 2; a better eigenvalue approximation with Global, but not more slope instability.


\section{Twin CR for Indefinite Matrices}

The conjugate residual method~\cite{HeSt,PaSa,Sa03} (CR) for indefinite symmetric matrices can also be implemented as a twin method.  Saad~\cite{Sa03} mentions that CR may not be needed, because CG generally performs well even for indefinite problems.  While this is the case, we have found a few examples where CR performs better, and one is now given.  

\begin{figure}[t!]
\begin{center}
\includegraphics[width=4.5in]{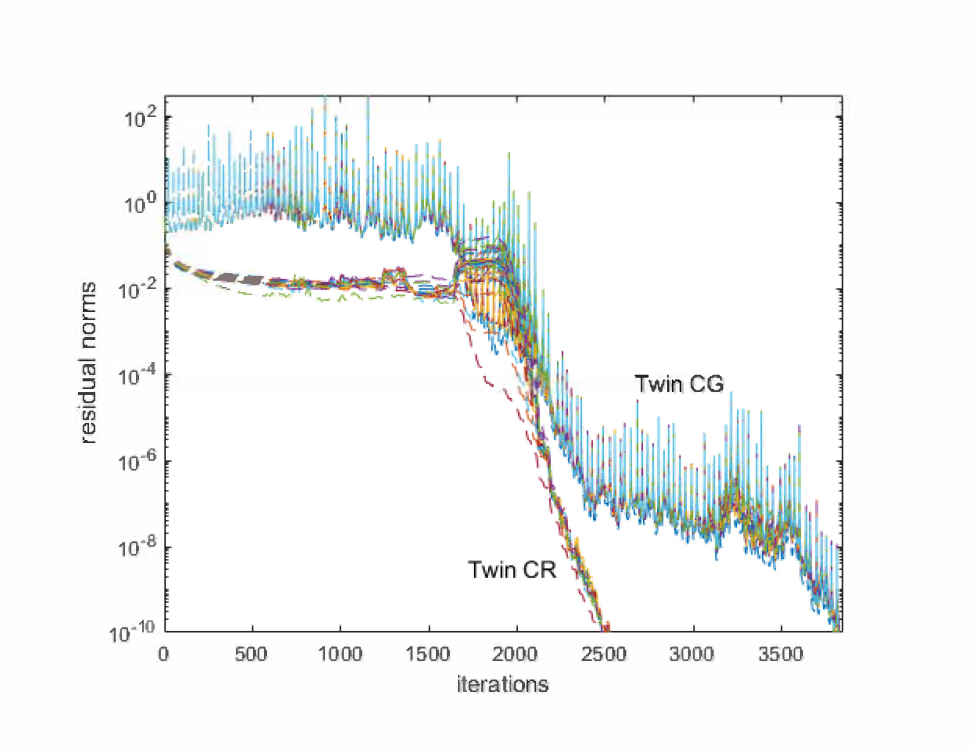}
\end{center}
\vspace*{-25pt}
\caption{\label{fig:TwinCR}  Example 13 with a simple Helmholtz matrix:  Twin CG and Twin CR are compared.  }
\end{figure}

{\it Example 13.} The matrix is from finite difference discretization of the 2-D shifted Laplacian equation $-u_{xx} - u_{yy} - 1000 \thinspace u = 0$ on the unit square.  So this is a simple Helmholtz problem.  The size is $n = 40{,}000$ and there are 20 right-hand sides.  Figure~\ref{fig:TwinCR}  shows that Twin CR converges faster and with less jumping up.  
Both Twin CG and Twin CR have all right-hand sides converging together, so the twin part is working for both methods.

\section{Seeded Twin CG}

The twin approach reduces vector operations, especially dot products, but it does not reduce matrix-vector products. For that, seeding~\cite{Sm87,SmPeMi,ChWa,seed} is often helpful.  Seeding reduces the size of residual vector components corresponding to eigenvectors with small eigenvalues and so deflates these eigenvalues.
Here seeding is added to Twin CG. The first phase has the seeding with CG solution of the first right-hand side system and simultaneous projection for the other systems.  As suggested in~\cite{seed}, there is only this one seeding.  Then the second phase is Twin CG applied to the second and other systems.

This method is given in Algorithm~\ref{alg:SeedTwin}. 
There is a possibly different tolerance for the first system than for the others, because over-solving the first system can assist the seeding.  However, going too far with the first system is not always better~\cite{seed}.  

\begin{algorithm}[h!]
\caption{Seeded Twin Conjugate Gradient}
\label{alg:SeedTwin}
\begin{algorithmic}[1]
\State Choose $rtol1$, the residual tolerance for the first right-hand side system, and $rtol2$, the tolerance for the other systems.  The number of right-hand sides is $nrhs$.
\State Apply CG to solve the first right-hand side to residual norm below $rtol1$.  Simultaneously, apply standard seeding to the other right-hand sides.
\State Run Twin CG for systems 2 through $nrhs$ with tolerance $rtol2$.  The second right-hand side system is the Twin CG base system (first system).  If desired, Twin/Global can be used.
\end{algorithmic}
\end{algorithm}

Some problems do not improve with seeding, for example the biharmonic matrix in Example 3. It has many multiple eigenvalues, and one seeding does not remove both eigenvector components corresponding to a double eigenvalue.  Block seeding~\cite{ChWa} should be tried.
Many matrices do benefit from seeding, and we show this next for a couple matrices from earlier in the paper.

\begin{figure}[t!]
\begin{center}
\includegraphics[width=4.5in]{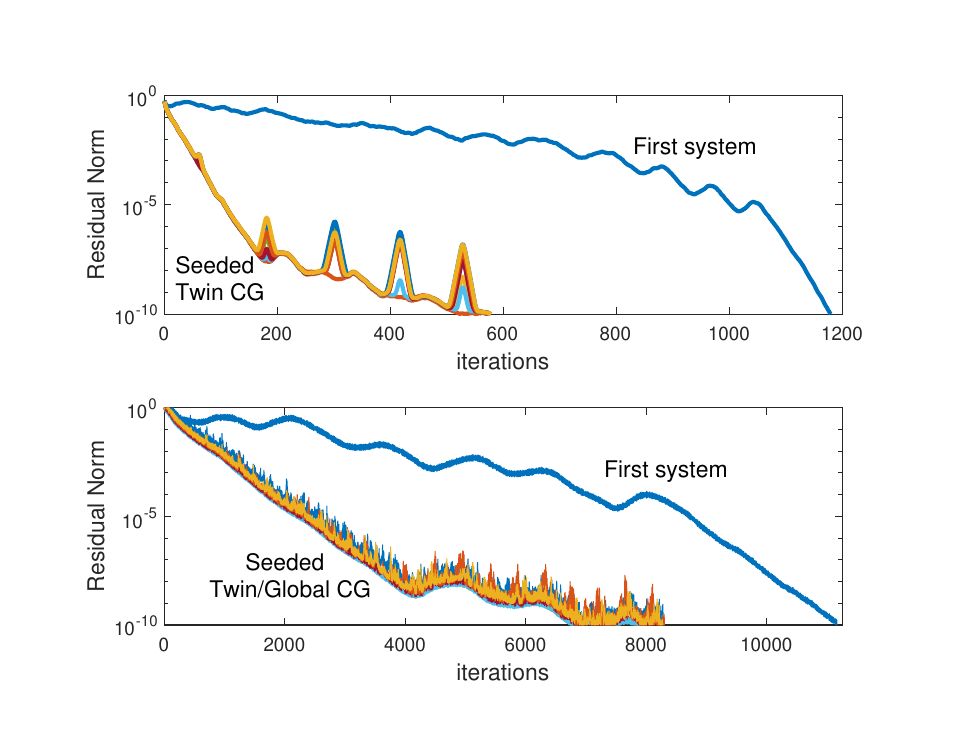}
\end{center}
\vspace*{-30pt}
\caption{\label{fig:SeedTw}  For Example 14, the top half has seeding applied to Twin CG for the matrix with an outstanding eigenvalue.  The bottom  has Seeded Twin/Global(4)\thinspace CG for the matrix Nd24k. }
\end{figure}

{\it Example 14.} 
We use the one large eigenvalue matrix from Examples 6 and 11 and the matrix Nd24K of Example 10.  There are 10 random right-hand sides.  Both $rtol1$ and $rtol2$ are set to $10^{-10}$.  The top part of Figure~\ref{fig:SeedTw} is for the first matrix, and it shows significant speedup for the seeded systems.  This is because seeding reduces small eigenvalue components.  It is interesting that also the spikes come a little slower.  The large eigenvalue component is also deflated by the seeding, but roundoff error brings it back so that spikes come.  

The matrix Nd24k is in the bottom of the figure.   Seeded Twin/Global(4) is shown, because without Global the Twin portion diverges as it did in Figure~\ref{fig:TwGl4}.  The seeding for Twin/Global gives a big improvement in convergence, especially initially.

Results are even better if less accuracy is needed, so if $rtol2$ is adjusted, but $rtol1$ is left the same.   For example with the first matrix, the Twin CG part with seeding converges to residual norm below $10^{-8}$ in only 248 iterations.  This compares to 1136 iterations for the first right-hand side system to reach that tolerance.  Similarly, the bottom of the figure shows convergence to $10^{-8}$ in 3934 iterations for right-hand sides 2 though $10$ versus 10120 iterations for the unseeded first system.
This also points out that seeding does not always deflate out small eigencomponents enough to be fully effective.  The convergence of seeded systems can slow down as the iteration proceeds.

\section{Block CG Comparison}

The block conjugate gradient method (Block CG) builds a large subspace that combines several Krylov subspaces, each with a right-hand side as starting vector.  This subspace is very effective, because it can develop approximations to eigenvectors corresponding to small eigenvalues~\cite{bgdr}.  Block CG can significantly reduce the number of iterations and so the number of matrix-vector products.  On the other hand, there are many more vector operations.  

It is not claimed that Twin CG is a replacement for Block CG, but as mentioned in the Introduction, it is worth considering and can be more efficient in some situations.  

Here we use the DR version of Block CG from~\cite{Du01} to avoid instability from the right-hand side degeneracy mentioned in the Introduction.  In fact, the basic version of Block CG does not converge with 30 right-hand sides in the following example; it almost reaches residual norms of $10^{-9}$ but then diverges. 

{\it Example 15.}  
The matrix is diagonal of size $n=100{,}000$ with diagonal entries $0.001, 0.01, 0.1, 1, 2, 3, \ldots  n-3$.  The right-hand sides are generated with random normal entries, then normed to one. 
Table~\ref{table:BlTw1} compares Twin CG with Block CG for six right-hand sides and for 30 right-hand sides.  Block CG uses far fewer matrix-vector products, 470 per right-hand side for the case of 30 right-hand sides compared to 3024 for Twin CG.  However, Block CG needs about 70 times more dot products than Twin CG.  Applying seeding to Twin CG cuts the matrix-vector products almost in half, so that it runs faster then Block CG.  We note that if the matrix-vector products were more expensive, Block CG could still give the best time.  If less accuracy is needed, say $rtol = 10^{-6}$, then Twin Seed CG is implemented with the first right-hand side still solved to $10^{-10}$ for better seeding.  It then takes 12.9 seconds to solve 30 right-hand sides compared to 32.8 for Block CG (not in the table).  Seeding gives up some of the gain compared to Block CG in dot products due to the seeding projections over the first right-hand side subspace.

\begin{table}\caption{\label{table:BlTw1}  Diagonal matrix of Example 15 with small eigenvalues.  Block CG is compared with Twin CG and Twin CG with Seeding.  For the last of these methods, the matrix-vector products are given for the first right-hand side and after the slash for each of the other ones.  With the last method, ``Twin Seed CG with $rn2 < 10^{-6}$", the first right-hand side system is solved to residual norm below $10^{-10}$ and used to seed the other systems, then the other right-hand sides are solved to tolerance of $10^{-6}$.  }
\begin{center}
\begin{tabular}{|c||c|c|c||c|c|c|c|c|}  \hline\hline
& \multicolumn{3}{|c||}{6 rhs}       &  \multicolumn{3}{|c|}{30 rhs }  \\  \hline
Method                  & Time          & mvp's         & dp's      & Time      & mvp's         & dp's      \\ 
                        & (sec's)       & per rhs       & (th's)    & (sec's)   & per rhs       & (th's)    \\   \hline \hline
Block CG                & 15.5          & 1064          & 45.8      & 36.8      & 470           & 438         \\ \hline
Twin CG                 & 12.3          & 3023          & 6.1       & 47.1      & 3024          & 6.3       \\ \hline 
Twin Seed CG            & 7.7           & 3017 / 1679   & 27.6      & 28.9      & 3017 / 1686   & 101       \\ \hline 
Twin Seed CG            & 3.8           & 3017 / 422    & 25.0      & 12.9      & 3017 / 427    & 98.6      \\
$rn2 < 10^{-6}$         &               &               &           &           &               &           \\ \hline 
\hline
\end{tabular}
\end{center}
\end{table}

{\it Example 16.}  
Three matrices are tested with 20 right-hand sides (as usual, generated random normal then normed to one).  The first matrix is designed to not have small eigenvalues that are easily deflated.  The smallest ones are packed together so they are slow to compute.   
The matrix is diagonal of size $n=100{,}000$ with diagonal entries $ 5, 5.01, 5.02 \ldots 10, 10.1, 10.2, \ldots 100,101, 102, \ldots, n-1301$.  
The next two matrices are the last two from Example 10, Cvxbqp1 and Consphere.  
The convergence level is $rtol = 10^{-10}$.  Global is needed for the last two matrices.  
For the diagonal matrix, Twin CG is much faster because of the reduction in vector operations.    Twin/Global(4) CG wins for Cvxbqp1, as Block CG does not reduce the matrix-vector products enough.  However, for Consphere, Block CG cuts matrix-vector products by a factor of three and runs twice as fast as Twin CG.

\begin{table}\caption{\label{table:BlTw2}  The three matrices are a diagonal matrix without small eigenvalues, then Cvxbqp1 and Consphere.  Twin CG is compared with Block CG for 20 right-hand sides.  For the last two matrices, Twin/Global(4) is used as in Example 10. }
\begin{center}
\begin{tabular}{|c||c|c||c|c|}  \hline\hline
& \multicolumn{2}{|c||}{ Twin CG }       &  \multicolumn{2}{|c|}{Block CG}  \\  \hline
Matrix                  & Time          & mvp's             & Time      & mvp's             \\ 
                        & (sec's)       & per rhs           & (sec's)   & per rhs           \\   \hline \hline
Diagonal                & 15.3          & 1627              & 68.1      & 1414              \\ \hline
Cvxbqp1                 & 228           & 19{,}262          & 366       & 12{,}853          \\ \hline 
Consphere               & 1557          & 26,638            &  751      & 8717      \\ \hline  
\hline
\end{tabular}
\end{center}
\end{table}

The best choice between Twin CG and Block CG depends on the situation.  Block CG may be best if the matrix-vector product is expensive.  Block also works well when there are small eigenvalues that can be deflated by the block subspace, though seeding may help Twin CG for this case.  Twin CG can be implemented even if the right-hand sides are not simultaneously available.  Also for parallel computing, the reduction in dot products may be important.

\section{Conclusion}

A new and simple approach is given for systems with multiple right-hand sides.  Twin CG applies the CG coefficients generated from the first right-hand side to other right-hand sides.  Their convergence often follows that of the first right-hand side.  This approach eliminates dot products from the solution of those right-hand sides and also allows blocking of most vector operations.

When there are a few outstanding eigenvalues, spikes can develop in the residual norm convergence due to ill-conditioning from steepness of the underlying polynomial at the outstanding eigenvalues.  However, the residual spikes self-correct.  This is because roundoff error causes symmetric Lanczos to create extra copies of outstanding eigenvalues.  Since these copies are roots of the residual polynomial, they reduce its slope near the eigenvalue.  

If there are many outstanding eigenvalues, there may not be self-correction at all of them at the same time.  The linear equations residual norms may never converge.  One method to correct this is deflating eigenvalues with linear factors.  But most effective is forming the coefficients for Twin CG using Global CG applied to several right-hand sides.  

This paper also gives the Twin Conjugate Residual method for indefinite systems.  Then Seed CG is combined with Twin CG, with possible addition of Global CG.

There are many possible topics for future research.  The twin approach can be applied to other iterative methods.  It will be particularly useful for nonsymmetric methods such as BiCG~\cite{La52,Sa03} and QMR~\cite{FrNa}, because the number of matrix-vector products can be significantly reduced (transposes are not needed except for the first right-hand side). 

We plan to work on improving seed methods, including seeding with Block CG.  The new methods will be applied to Twin CG. 

Twin CG and other twin methods may be useful for polynomial approximations to the inverse~\cite{PolyApprInv}.  This has applications; see the  Multilevel Monte Carlo in~\cite{MultPolyMonteCarlo} for an example.  For this, it could be useful that twin methods can give varying accuracy of inverse approximations developed from solution of just one system.

\section*{Acknowledgments}  Thanks for an anonymous suggestion for improving Theorem 3.

\bibliographystyle{siam}
\bibliography{morgan}

@article{BiFr,
  Author={S. Birk and A. Frommer},
  Title="A deflated conjugate gradient method for multiple right hand sides and multiple shifts",
  Journal={Numer. Algorithms},
  Year={2014},
  Volume=67,
  Pages={507-529}     }

@article{ChWa,
  Author={ T. F. Chan and W. Wan},
  Title="Analysis of Projection Methods for Solving Linear Systems with Multiple
Right-Hand Sides",
  Journal={SIAM J. Sci. Comput.},
  Year=1997,
  Volume=18,
  Pages={1698-1721}     }

@article{Do88,
  Author={Z. Dostál},
  Title="Conjugate gradient method with preconditioning by projector",
  Journal={Int. J. Comput. Math.},
  Year=1988,
  Volume=23,
  Pages={315-323}     }

@article{Du01,
  Author={A. A. Dubrulle},
  Title="Retooling the method of block conjugate gradients",
  Journal={Elec. Trans. Numer. Anal.},
  volume={12},pages={216-233}, year={2001}     }

@article{FrNa,
  Author={R. W. Freund and N. M. Nachtigal},
  Title="{QMR}: a Quasi-minimal Residual Method for Non-{H}ermitian Linear
Systems",
  Journal={Numer. Math.},
  Year=1991,
  Volume=60,
  Pages={315-339}     }

@article{Gr97,
  Author={A. Greenbaum},
  Title="Estimating the attainable accuracy of recursively computed residual methods",
  Journal={SIAM J. Matrix Anal. Appl.},
  Year=1997,
  Volume=18,
  Pages={535-551}     }

@article{GrSt,
  Author={A. Greenbaum and Z. Strakos},
  Title="Predicting the Behavior of Finite Precision {L}anczos and Conjugate Gradient Computations ",
  Journal={SIAM J. Matrix Anal. Appl.},
  Year=1992,
  Volume=13,
  Pages={121-137}     }

@article{GuSt,
  Author={M. H. Gutknecht and  Z. Strakoš},
  Title="Accuracy of two three-term and three two-term recurrences for {K}rylov space solvers",
  Journal={SIAM J. Matrix Anal. Appl.},
  Year=2000,
  Volume=22,
  Pages={213–229}     }

@article{HeSt,
  Author={M. R. Hestenes and E. Stiefel},
  Title="Methods of Conjugate Gradients for Solving Linear Systems",
  Journal={J. Res. Nat. Bur. Standards},
  Year=1952,
  Volume=49,
  Pages={409--436}     }

@article{JbMeSa,
title = {Global {FOM} and {GMRES} algorithms for matrix equations},
journal = {Appl. Numer. Math.},
volume = {31},
pages = {49-63},
year = {1999},
author = {K. Jbilou and A. Messaoudi and H. Sadok}  }

@article{JiLi,
  Author={H. Ji and Y. Li},
  Title="A breakdown-free block conjugate gradient method",
  Journal={BIT},
  Year=2017,
  Volume=57,
  Pages={379-403}  }

@article{KaRi,
  Author={K. Kahl and H. Rittich},
  Title="The deflated conjugate gradient method: Convergence, perturbation and accuracy",
  Journal={Linear Algebra Appl.},
  Year=2017,
  Volume={515},
  Pages={111-129}     }

@article{La52,
  Author={C. Lanczos},
  Title="Solution of Systems of Linear Equations by Minimized Iterations",
  Journal={J. Res. Nat. Bur. Standards},
  Year=1952,
  Volume=49,
  Pages={33-53}     }

@article{MeSt,
  Author={G. A. Meurant and Z. Strakos},
  Title="The {L}anczos and Conjugate Gradient Algorithms in Finite Precision Arithmetic",
  Journal={Acta Numerica},
  Year=2006,
  Volume=15,
  Pages={471-542}     }

@article{IE,
  Author={R. B. Morgan},
  Title="Computing Interior Eigenvalues of Large Matrices",
  Journal={Linear Algebra Appl.},
  Year=1991,
  Volume={154--156},
  Pages={289--309}     }

@article{bgdr,
  Author={R. B. Morgan},
  Title="Restarted Block-{GMRES} with Deflation of Eigenvalues",
  Journal={Appl. Numer. Math.},
  Year=2005,
  Volume=54,
  Pages={222-236}    }

@article{Lan-DR,
  Author={A. M. Abdel-Rehim and R. B. Morgan and D. A. Nicely and W. Wilcox},
  Title="Deflated and Restarted Symmetric {L}anczos Methods for Eigenvalues and Linear Equations with Multiple Right-Hand Sides",
  Journal={SIAM J. Sci. Comput.},
  Year=2010,
  Volume=32,
  Pages={129-149}    }

@article{seed,
  Author={A. M. Abdel-Rehim and R. B. Morgan and W. Wilcox},
  Title="Improved Seed Methods for Symmetric Positive Definite Linear Equations with Multiple Right-hand Sides",
  Journal={Numer. Linear Algebra Appl.},
  Volume={21},
  pages={453-471},
  year={2014}}

@article{PPArn,
  Author={M. Embree and J. A. Loe and R. B. Morgan},
  Title="Polynomial Preconditioned {A}rnoldi with Stability Control",
  Journal={SIAM J. Sci. Comput.},
  Year=2021,
  Volume=43,
  Pages={ A1-A25}   }

@article{PPGStable,
  Author={J. A. Loe and R. B. Morgan},
  Title="Toward Efficient Polynomial Preconditioning for {GMRES}",
  Journal={Numer. Linear Algebra Appl.},
  Volume={29},
  pages={1-21},
  year={2021}}

@article{MultPolyMonteCarlo,
  Author={P. Lashomb and R. B. Morgan and T. Whyte and W. Wilcox},
  Title="Multi-polynomial {M}onte {C}arlo for {QCD} Trace Estimation",
  Journal={Comput. Phys. Commun.},
  Volume={300},
  pages={109163-1 - 109163-10},
  year={2024}}

@article{PolyApprInv,
  Author={M. Embree and J. A. Henningsen and J. Jackson and R. B. Morgan},
  Title="Polynomial Approximation to the Inverse of a Large Matrix",
  Journal={SIAM J. Sci. Comput.},
  Year=2025,
  Volume=48,
  Pages={ S258-S284}   }

@unpublished{PPIndef,
  Author={H. Henson and R. B. Morgan },
  Title="Polynomial Preconditioning for Indefinite Matrices",
  Year=2025,
  Institution={Baylor University},
  Note = {https://arxiv.org/html/2510.14816v1} }

@article{Ni,
  Author={R. A. Nicolaides},
  Title="Deflation of Conjugate Gradients with Applications to Boundary Value
Problems",
  Journal={SIAM J. Numer. Anal.},
  Year=1987,
  Volume=24,
  Pages={355-365}    }

@article{NiYe,
  Author={A. A. Nikishin and Y. Yu. Yeremin},
  Title="Variable Block {CG} Algorithms for Solving Large Sparse Symmetric
Positive Definite Linear Systems on Parallel Computers, {I}: General Iterative
Scheme",
  Journal={SIAM J. Matrix Anal. Appl.},
  Year=1995,
  Volume=16,
  Pages={1135-1153}     }

@article{OL80,
  Author={D. P. O'Leary},
  Title="The Block Conjugate Gradient Algorithm and Related Methods",
  Journal={Linear Algebra Appl.},
  Year=1980,
  Volume={29},
  Pages={293-322}     }

@article{OL87,
  Author={D. P. O'Leary},
  Title="Parallel implementation of the block conjugate gradient algorithm",
  Journal={Parallel Comput.},
  Year=1987,
  Volume={5},
  Pages={127-139}     }

@unpublished{Paige71,
  Author={C. C. Paige},
  Title="The Computation of Eigenvectors and Eigenvalues of Very Large Sparse Matrices",
  Year=1971,
  Note = "PhD Thesis, University of London"  }

@article{PaSa,
  Author={C. C. Paige and M. A. Saunders},
  Title="Solution of Sparse Indefinite Systems of Linear Equations",
  Journal={SIAM J. Numer. Anal.},
  Year=1975,
  Volume=12,
  Pages={617-629}     }

@article{Pa76,
  Author={C. C. Paige},
  Title="Error analysis of the {L}anczos algorithm for tridiagonalizing a symmetric matrix",
  Journal={IMA J. Appl. Math.},
  Year=1976,
  Volume=18,
  Pages={341-349}     }

@book{Pa,
  Author={B. N. Parlett},
  Title="The Symmetric Eigenvalue Problem",
  Publisher={Prentice-Hall},
  Year=1980,
  Address={Englewood Cliffs, N.J.}     }

@book{Sa03,
  Author={Y. Saad},
  Title="Iterative Methods for Sparse Linear Systems, 2nd Edition",
  Publisher={SIAM},
  Year=2003,
  Address={Philadelphia, PA}     }

@book{Sa11,
  Author={Y. Saad},
  Title="Numerical Methods for Large Eigenvalue Problems, 2nd Edition",
  Publisher={SIAM},
  Year=2011,
  Address={Philadelphia, PA}      }

@article{SaYeErGu,
  Author={ Y. Saad and M.~C. Yeung and J. Erhel and F. Guyomarc'h},
  Title="A Deflated Version of the Conjugate Gradient Algorithm",
  Journal={SIAM J. Sci. Comput.},
  Year=2000,
  Volume=21,
  Pages={1909-1926}     }

@article{Salk06,
title = {{CG}-type algorithms to solve symmetric matrix equations},
journal = {Appl. Math. Comput.},
volume = {172},
pages = {985-999},
year = {2006},
author = {D. K. Salkuyeh}  }

@phdthesis{Sm87,
  Author={C. F. Smith},
  Title="The Performance of Preconditioned Iterative Methods in Computational Electromagnetics",
  School={University of Illinois at Urbana-Champaign},
  Address={Urbana, IL},
  Year=1987   }

@article{SmPeMi,
  Author={C. Smith and A. Peterson and R. Mittra},
  Title="A Conjugate Gradient Algorithm for the Treatment of Multiple Incident Electromagnetic Fields",
  Journal={IEEE Trans. Anten. Propag.},
  Year=1989,
  Volume=37,
  Pages={1490-1493}     }

@article{TiMeSi,
  Author={P. Tich\'y and G. Meurant and D. Šimonová},
  Title="Block {CG} algorithms revisited",
  Journal={Numer. Algorithms},
  Year=2025,
  Volume=100,
  Pages={1527-1553}     }

\end{document}